\documentclass{article}
\usepackage{amsmath,amssymb,amsthm,mathrsfs}
\numberwithin{equation}{section}
\newtheorem{theorem}{Theorem}[section]
\newtheorem{lemma}[theorem]{Lemma}
\newtheorem{proposition}[theorem]{Proposition}
\newtheorem{corollary}[theorem]{Corollary}
\newtheorem{conjecture}[theorem]{Conjecture}

\title{The Strong Littlewood Theorem for Every $N$ and a Simpler Inverse Theorem}
\author{Abdulaziz E. Alsalem\thanks{University of Warwick, abdulaziz.alsalem@warwick.ac.uk}}
\date{}

\begin{document}
\maketitle
{\renewcommand{\thefootnote}{}\footnotetext{Lean formalisation: https://doi.org/10.5281/zenodo.25935319}}
\begin{abstract}
We prove that $\lVert\widehat{1_A}\rVert_1\geq\lVert\widehat{1_{[N]}}\rVert_1+1/250$ for every non-progression $A$ of size $N$ and give a much shorter argument for the inverse Littlewood theorem. The paper is fully formalised in Lean.
\end{abstract}

\section*{Introduction}
\addcontentsline{toc}{section}{Introduction}
In \cite{A}, we proved the inverse Littlewood conjecture and the strong Littlewood conjecture, namely that $c=4/\pi^2-o(1)$ in $\lVert\widehat{1_A}\rVert_1\geq c\log N$ for $A\subset\mathbb Z$ of size $N$; see that paper and \cite{BG} for the history of the conjectures. We also proved the so-called `strong Littlewood theorem' for large values of $N$; here we settle it for every value of $N$. That is, we show that $\lVert\widehat{1_A}\rVert_1\geq\lVert\widehat{1_{[N]}}\rVert_1+1/250$ for every non-progression $A\subset\mathbb Z$ of size $N$ (Theorem~\ref{3.2}), settling \cite[Conjecture 5.2]{A}.

For the strong theorem, we use a computer-assisted argument to avoid the complicated machinery of the proof in \cite{A}. The argument for the inverse conjecture in that paper rested on a result \cite[Theorem 3.1]{A} whose proof was very long and somewhat tedious. We give a much shorter and simpler proof of a stronger form of that result (Theorem~\ref{2.1}). It follows that if a finitely supported nonzero $a:\mathbb Z\to\mathbb Z$ satisfies $\lVert\widehat a\rVert_1\leq K\log\lVert a\rVert_2^2$, then for every $\eta>0$ it agrees with a sum of $O_{K,\eta}(1)$ functions $\pm1_P$, where each $P$ is a progression, outside at most $\lVert a\rVert_2^{2\eta}$ points (Corollary~\ref{2.2}).

\section{Preliminaries}
We give the basic notation and definitions. The only subtlety is that integrals without bounds are taken to be over $\mathbb T$ for the entirety of the paper. We write $I(m)=\{m,m-1,\dots\}$ and $[N]=\{1,\dots,N\}$. Define $\tau_ha(n)=a(n-h)$ and $\delta_ha=a-\tau_ha$ for $a:\mathbb Z\to\mathbb C$. A \textit{progression sum} is $\mathscr{P}=\sum_{j=1}^k\varepsilon_j1_{P_j}$, where $k\geq0$, $\varepsilon_j\in\{-1,1\}$ and the $P_j$ are progressions, the \textit{terms} of $\mathscr P$. For $f\in L^2(\mathbb T)$ and $s>0$, let
\begin{equation}\label{eq1.1}
H_f(s)=s\int\log\Bigl(1+\frac{\lvert f(\theta)\rvert^2}{s^2}\Bigr)\,d\theta,
\qquad\text{so that}\quad
\int_0^\infty H_f(s)\,\frac{ds}{s}=\pi\lVert f\rVert_1.
\end{equation}
We need quite a few lemmas, some of which are adapted from \cite{A}. The first five are for the inverse theorem and the last two are for the strong theorem.

\begin{lemma}\label{1.1}
Let $f\in L^2(\mathbb{T})$ and $s>0$. There is $u:\mathbb{T}\to\mathbb{C}$ satisfying $\widehat{u}(n)=0$ for $n<0$, $\widehat{u}(0)=1$, and $\lvert u\rvert^2=\exp(H_f(s)/s)(1+\lvert f\rvert^2/s^2)^{-1}$.
\end{lemma}

\begin{proof}
Let $u$ be the outer function with $\lvert u\rvert=\exp(H_f(s)/2s)(1+\lvert f\rvert^2/s^2)^{-1/2}$ and $\widehat u(0)>0$, for which $\widehat u(0)=\exp\int\log\lvert u\rvert\,d\theta=1$.
\end{proof}

\begin{lemma}\label{1.2}
Let $f\in L^2(\mathbb{T})$, $m\in\mathbb{Z}$ and $\alpha\geq0$. If $b:\mathbb{Z}\to\mathbb{Z}$ satisfies $\lVert(\widehat{f}-b)1_{I(m)}\rVert_2^2\leq\alpha$, then $\lVert b1_{I(m)}\rVert_2^2\leq16(1+\alpha)\exp(4\pi\lVert f\rVert_1)$.
\end{lemma}

\begin{proof}
Fix $s$ with $16(1+\alpha)\leq s\leq\lVert b1_{I(m)}\rVert_2^2$. We first show that $H=H_f(s)$ is greater than $1/4$. Let $u$ be as in Lemma~\ref{1.1}, and let $j\leq m$ be the least integer with $\lVert b1_{I(j)}\rVert_2^2\geq s$. On $I(j)$, we have $\widehat{uf}-b=\widehat u*((\widehat f-b)1_{I(j)})+\widehat{u-1}*(b1_{I(j-1)})$, where $\sum_{n<j}\lvert b(n)\rvert\leq\sum_{n<j}\lvert b(n)\rvert^2<s$. From this and the identity $\lVert uf\rVert_2^2+s^2\lVert u-1\rVert_2^2=s^2(\exp(H/s)-1)$, we obtain
$\sqrt s\leq\lVert uf\rVert_2+s\lVert u-1\rVert_2+\lVert u\rVert_\infty\sqrt\alpha\leq s\sqrt{2(\exp(H/s)-1)}+\exp(H/2s)\sqrt\alpha$, which is false for $H\leq1/4$.
Now integrate $H_f(s)>1/4$ against $ds/s$ over $16(1+\alpha)\leq s\leq\lVert b1_{I(m)}\rVert_2^2$ and use \eqref{eq1.1}.
\end{proof}

\begin{lemma}\label{1.3}
Let $c,\Lambda>0$. There is $C=C(c,\Lambda)$ such that the following holds for $t\geq C$. Let $S=-S\subset\mathbb Z$ be finite with $\lvert S\rvert\geq ct$, and put $q=\gcd S$. Suppose that $b:\mathbb Z\to\mathbb Z$ is finitely supported with $\lVert b\rVert_2^2>Ct$, and that $\lVert\delta_sb\rVert_2^2\leq\Lambda t$ for all $s\in S$. Then $S\subset[-\Lambda qt,\Lambda qt]$, and $pq$ is a sum of at most $C$ elements of $S$ for each integer $1\leq p\leq t$.
\end{lemma}

\begin{proof}
Let $M=\max S$, write $\overline X$ for the image of $X\subset\mathbb Z$ in $\mathbb Z/M\mathbb Z$, and put $R=\overline{\operatorname{supp}b}$. Every residue class modulo $M$ that meets $\operatorname{supp}b$ contains at least two points where $\delta_Mb\neq0$, so $2\lvert R\rvert\leq\lVert\delta_Mb\rVert_2^2\leq\Lambda t$.
The set $\overline S$ is symmetric, contains $0$ and generates $q\mathbb Z/M\mathbb Z$. If $x\in(j+2)\overline S\setminus(j+1)\overline S$, then $x+\overline S\subset(j+3)\overline S\setminus j\overline S$. By induction, $\lvert3k\overline S\rvert\geq k\lvert\overline S\rvert\geq k\lvert S\rvert/3\geq kct/3$ for every $k\geq1$ with $3k\overline S\neq q\mathbb Z/M\mathbb Z$.

Fix $k=\lfloor3\Lambda/c\rfloor+1$, and let $E\subset3kS$ contain exactly one element of each class in $3k\overline S$. For each $x\in\operatorname{supp}b$, all but at most $\lvert R\rvert$ elements $y\in E$ satisfy $b(x+y)=0$ and hence $\lvert\delta_yb(x+y)\rvert=\lvert b(x)\rvert$. Summing over $x$ and $y$, we find
$(\lvert E\rvert-\lvert R\rvert)\lVert b\rVert_2^2\leq\sum_{y\in E}\lVert\delta_yb\rVert_2^2\leq9k^2\Lambda t\lvert E\rvert.$
For $C\geq18k^2\Lambda$, this means that $\lvert E\rvert<2\lvert R\rvert\leq\Lambda t<kct/3$, so $3k\overline S=q\mathbb Z/M\mathbb Z$ and $ct/3\leq\lvert\overline S\rvert\leq M/q\leq\Lambda t$. In particular, $S\subset[-\Lambda qt,\Lambda qt]$. Finally, each $pq$ with $1\leq p\leq t$ can be written as $y+jM$ with $y\in E$ and $\lvert j\rvert\leq3k+3/c$, so $pq$ is a sum of at most $6k+3/c$ elements~of~$S$.
\end{proof}

\begin{lemma}\label{1.4}
Let $n\geq0$ and $\Lambda>0$. There is $C=C(n,\Lambda)$ such that the following holds for $t\geq C$. Let $1\leq q_1\leq\dots\leq q_n$ be integers with $q_j\geq C\gcd(q_i,q_j)$ for $i<j$, and let $a:\mathbb Z\to\mathbb Z$ be finitely supported with $\lVert\delta_{p_1q_1}\cdots\delta_{p_nq_n}a\rVert_2^2\leq\Lambda t$ for all integers $1\leq p_1,\dots,p_n\leq t$. Then there is $\mathscr P$ with at most $C$ terms, each of at most $C\lVert a\rVert_1$ points and with difference divisible by one of the $q_i$, such that $\lVert a-\mathscr P\rVert_2^2\leq Ct$.
\end{lemma}

\begin{proof}
We use induction on $n$. The case $n=0$ is trivial. Put $q=q_1$. Applying the induction hypothesis to $\delta_{pq}a$ for each integer $1\leq p\leq t$, we may write $\delta_{pq}a=\mathscr P_p+\rho_p$, where $\lVert\rho_p\rVert_2^2\ll t$ and $\mathscr P_p$ has at most $k\ll1$ terms, each of $O(\lVert a\rVert_1)$ points and with difference divisible by one of $q_2,\dots,q_n$. Put $m=6k+1$ and take $C\geq m$. None of $q,2q,\dots,(m-1)q$ is divisible by any of $q_2,\dots,q_n$, so each term of each $\mathscr P_p$ contains at most one of $x-q,\dots,x-mq$ for every $x\in\mathbb Z$. Let $\mathscr Q(x)$ be the median of $\mathscr P_1(x),\dots,\mathscr P_m(x)$. By inclusion--exclusion, $\mathscr Q$ is a sum of $O(1)$ functions $\pm1_P$, where each $P$ is an intersection of terms of $\mathscr P_1,\dots,\mathscr P_m$.

Put $b=a-\mathscr Q$. We claim that $\lVert\delta_{pq}b\rVert_2^2\ll t$ for every integer $1\leq p\leq t$.
Let $X$ be the set of $x$ such that $\rho_i(x-jq)\neq0$ for some $1\leq i\leq m$ and $0\leq j\leq m$, so that $\lvert X\rvert\ll t$. If $x\notin X$, then $a(x-iq)=a(x)-\mathscr P_i(x)$ for $1\leq i\leq m$, and $b(x)$ is the median of the integers $a(x-q),\dots,a(x-mq)$. Two of these, $a(x-iq)$ and $a(x-jq)$ with $i<j$, can only differ if $x-iq$ lies in a term of $\mathscr P_{j-i}$, which happens for at most $k(m-1)$ pairs $(i,j)$. 
On average, each of the integers therefore differs from at most $2k$ of the others, so some value is taken at least $m-2k=4k+1>m/2$ times. This value is $b(x)$.

Now fix an integer $1\leq p\leq t$. If $x,x-pq\notin X$ and $\rho_p(x-iq)=0$ for $1\leq i\leq m$, then $a(x-iq)\neq a(x-pq-iq)$ for at most $k$ of these $i$, which forces $b(x-pq)=b(x)$. This covers all but $O(t)$ integers $x$, and the claim follows from the bound $\lvert\delta_{pq}b\rvert\leq3k+\lvert\rho_p\rvert$.

Let $L=\lfloor t\rfloor$, and choose $h\in\{0,1,\dots,L-1\}$ uniformly at random. For $x=r+iq$ with $0\leq r<q$, define $\mathscr P'(x)=b(x-pq)$, where $p\in\{0,1,\dots,L-1\}$ and $p\equiv i-h\pmod L$. We have $\mathbb E\lVert b-\mathscr P'\rVert_2^2=\sum_{p=0}^{L-1}\lVert\delta_{pq}b\rVert_2^2/L\ll t$ and $\mathbb E\lVert\mathscr P'\rVert_1=\lVert b\rVert_1\ll\lVert a\rVert_1$.
Moreover, $\delta_q\mathscr P'(x)$ is $\delta_{Lq}b(x)$ if $p=0$ and $0$ otherwise, so $\mathbb E\lVert\delta_q\mathscr P'\rVert_1=\lVert\delta_{Lq}b\rVert_1/L\leq\lVert\delta_{Lq}b\rVert_2^2/L\ll1$. By Markov's inequality, there is $h$ with $\lVert b-\mathscr P'\rVert_2^2\ll t$, $\lVert\mathscr P'\rVert_1\ll\lVert a\rVert_1$ and $\lVert\delta_q\mathscr P'\rVert_1\ll1$. Since $\mathscr P'$ is integer-valued and finitely supported, it is a progression sum with at most $\lVert\delta_q\mathscr P'\rVert_1$ terms, each of difference $q$ and contained in $\operatorname{supp}\mathscr P'$. We may take $\mathscr P=\mathscr Q+\mathscr P'$.
\end{proof}

\begin{lemma}\label{1.5}
Let $n\geq0$ and $K\geq1$. There is $C=C(n,K)$ such that the following holds for $t\geq C$. Let $S_1,\dots,S_n\subset\mathbb Z$ be finite with $S_i=-S_i$ and $\lvert S_i\rvert\geq t/K$, and suppose that $\lvert S_i\cap(x+S_j)\rvert\leq t/C$ for all $i\neq j$ and $x\in\mathbb Z$. If $a:\mathbb Z\to\mathbb Z$ is finitely supported and $\lVert\delta_{s_1}\cdots\delta_{s_n}a\rVert_2^2\leq Kt$ for all $s_1\in S_1,\dots,s_n\in\nobreak S_n$, then there is $\mathscr P$ with at most $C$ terms, each of at most $C\lVert a\rVert_1$ points, such that $\lVert a-\mathscr P\rVert_2^2\leq Ct$.
\end{lemma}

\begin{proof}
We again use induction on $n$, and the case $n=0$ is trivial. Let $C'$ be the constant in Lemma~\ref{1.3} for $c=1/K$ and $\Lambda=K$. If there is $i$ with $\lVert\prod_{j\neq i}\delta_{s_j}a\rVert_2^2\leq C't$ for all $s_j\in S_j$, we are done by induction. If not, we can apply Lemma~\ref{1.3} to each $S_i$, with $b=\prod_{j\neq i}\delta_{s_j}a$ for some $s_j$. Writing $q_i=\gcd S_i$, we find that $S_i\subset[-Kq_it,Kq_it]$ and that $pq_i$ is a sum of at most $C'$ elements of $S_i$ for each integer $1\leq p\leq t$. Repeated use of the identity $\delta_{x+y}=\delta_x+\tau_x\delta_y$ now gives $\lVert\delta_{p_1q_1}\cdots\delta_{p_nq_n}a\rVert_2\leq C'^n\sqrt{Kt}$ for all integers $1\leq p_1,\dots,p_n\leq t$. We may assume that $q_1\leq\dots\leq q_n$. Let $i<j$ and $d=\gcd(q_i,q_j)$. The set $S_j-S_i$ consists of multiples of $d$ in $[-2Kq_jt,2Kq_jt]$,
so $t^2/K^2\leq\lvert S_i\rvert\lvert S_j\rvert=\sum_{x\in S_j-S_i}\lvert S_j\cap(x+S_i)\rvert\leq5Kq_jt^2/Cd$, that is, $q_j/d\geq C/5K^3$. If $C$ is large enough, the result follows from Lemma~\ref{1.4}.
\end{proof}

In what follows, $z$ is a random variable uniformly distributed on $\partial\mathbb D$. For $f\in L^2(\partial\mathbb D)$ and $s>0$, we write $M_f(s)=s^2\exp(H_f(s)/s)=\exp\mathbb E\log(s^2+\lvert f\rvert^2)$ and $T(f)=\int_1^\infty H_f(s)\,ds/s$.

On $\partial\mathbb D$, the columns of the matrix $F$ below are orthogonal and have norm $(s^2+\lvert f\rvert^2)^{1/2}$, so, using the Frobenius norm, $\mathbb E\lvert uFV\rvert^2=M_f(s)\,\mathbb E\lvert V\rvert^2$ for $u$ as in Lemma~\ref{1.1} and any $2\times2$ matrix $V$ of polynomials. The skew-symmetry of the maps $Q_j$ in Lemma~\ref{1.6} eliminates the coefficients of $u$.

\begin{lemma}\label{1.6}
Let $A\subset\mathbb Z$ be finite with $\min A=0$ and $\max A=m$, and let $s>0$. Put
$$f(z)=\sum_{n\in A}z^n,\qquad g(z)=\sum_{n\in A}z^{m-n},\qquad F=\begin{pmatrix}f&-sz^m\\s&g\end{pmatrix}.$$
For $p\in\mathbb R[z]$ with $p(0)=1$ and $V\in\mathbb R[z]^{2\times2}$, write $Z=pFV=\sum_nZ_nz^n$. If $Q_0,\dots,Q_J$ are skew-symmetric linear maps on $\mathbb R^{2\times2}$, then
\begin{equation}\label{eq1.3}
M_f(s)\,\mathbb E\lvert V\rvert^2\geq\lvert Z_0\rvert^2+2\langle Z_0,W_0\rangle-\sum_{n=1}^J\lvert W_n\rvert^2,
\end{equation}
where $W_n=\sum_{j=n}^JQ_jZ_{j-n}$, $\langle x,y\rangle=\sum_{i,j}x_{ij}y_{ij}$ and $\lvert x\rvert^2=\sum_{i,j}\lvert x_{ij}\rvert^2$.
\end{lemma}

\begin{proof}
Let $u$ be the function in Lemma~\ref{1.1}, and write $X=uFV=\sum_{n\geq0}X_nz^n$. Since $g=z^m\overline f$ on $\partial\mathbb D$, we have $\lvert X\rvert^2=\lvert u\rvert^2(s^2+\lvert f\rvert^2)\lvert V\rvert^2=M_f(s)\lvert V\rvert^2$ there, and so $\sum_{n\geq0}\lvert X_n\rvert^2=M_f(s)\,\mathbb E\lvert V\rvert^2$. If $u/p=\sum_{i\geq0}c_iz^i$ near $0$, then $X_n=\sum_{i\leq n}c_iZ_{n-i}$ and $X_0=Z_0$. By the skew-symmetry of the $Q_j$,
$$\sum_{n=0}^J\langle X_n,W_n\rangle=\sum_{0\leq i\leq j\leq J}c_i\sum_{n=i}^j\langle Z_{n-i},Q_jZ_{j-n}\rangle=0.$$
This gives $2\langle Z_0,W_0\rangle=-2\sum_{n=1}^J\langle X_n,W_n\rangle\leq\sum_{n=1}^J(\lvert X_n\rvert^2+\lvert W_n\rvert^2)$.
\end{proof}

\begin{lemma}\label{1.7}
Let $f(z)=p(z^2)+zq(z^2)$, where $p$ and $q$ are nonzero polynomials with coefficients in $\{0,1\}$. Put $m=p(1)$, $n=q(1)$ and $N=m+n$. Then
\begin{gather}
T(f)\geq T(p)+\log(1+1/M_f(1)),\label{eq1.4}\\
T(f)\geq\frac{T(p)+T(q)}2+\int_1^2H_f(s)\,\frac{ds}s+\gamma,\label{eq1.5}
\end{gather}
where $\gamma\geq0$ and $2(m^2+n^2+2)\gamma^2+8(N+2)\gamma=(m-n)^2$.
\end{lemma}

\begin{proof}
Put $x=\lvert p(z^2)\rvert$ and $y=\lvert q(z^2)\rvert$. For $s>0$, let $\omega={\lvert(s+ix)^2+y^2\rvert}=(s^2+(x+y)^2)^{1/2}(s^2+(x-y)^2)^{1/2}$. We have $\lvert f(z)\rvert^2+\lvert f(-z)\rvert^2=2x^2+2y^2$ and $\bigl\lvert\lvert f(z)\rvert^2-\lvert f(-z)\rvert^2\bigr\rvert\leq4xy$, so $(s^2+\lvert f(z)\rvert^2)(s^2+\lvert f(-z)\rvert^2)\geq\omega^2$. This gives $H_f(s)/s\geq\mathbb E\log(\omega/s^2)$, because $z$ and $-z$ have the same distribution. Integrating over $s\geq1$ and using $(d/dt)\int_1^\infty\log(1+(x\pm t)^2/s^2)\,ds=\pm2\tan^{-1}(x\pm t)$, we obtain $T(f)-T(p)\geq\mathbb E\int_0^y\psi\,dt$, where $\psi=\tan^{-1}(x+t)-\tan^{-1}(x-t)$. 

Now put $s=1$. For $0\leq t\leq y$, we have $\psi\geq\sin\psi=2t/{\lvert(1+ix)^2+t^2\rvert}\geq2t/(\omega+y^2-t^2)$, so $T(f)-T(p)\geq\mathbb E\log(1+y^2/\omega)\geq\log(1+\exp\mathbb E\log(y^2/\omega))$ by Jensen's inequality. This proves \eqref{eq1.4}, because $\mathbb E\log\omega\leq\log M_f(1)$ and, by Jensen's formula, $\mathbb E\log y\geq0$.

For \eqref{eq1.5}, let $s>0$ again, and put $\sigma=s^2+2x^2+2y^2$ and $r=\omega/\sqrt\sigma$, so that $r^2=s^2+(x^2-y^2)^2/\sigma$. We have $(s^2+4x^2)(s^2+4y^2)=\sigma^2-4(x^2-y^2)^2$, and hence
\begin{align*}
\log\frac\omega{s^2}-\frac14\log\frac{(s^2+4x^2)(s^2+4y^2)}{s^4}
&=\log\frac rs-\frac14\log\Bigl(1-\frac{4(x^2-y^2)^2}{\sigma^2}\Bigr)\\
&\geq1-\frac sr\Bigl(1-\frac{(x^2-y^2)^2}{\sigma^2}\Bigr)=1-\frac{dr}{ds}.
\end{align*}
Now integrate $H_f(s)/s\geq\mathbb E\log(\omega/s^2)$ over $s\geq2$, substituting $2s$ for $s$ in the terms with $s^2+4x^2$ and $s^2+4y^2$. Since $r-s\to0$ as $s\to\infty$, this gives \eqref{eq1.5} with $\gamma'$ in place of $\gamma$, where $\gamma'$ is the value of $\mathbb E(r-2)$ at $s=2$. For $s=2$, we have $\mathbb E\sigma=2N+4$, $\sigma\leq2(m^2+n^2+2)$ and $(x^2-y^2)^2=(r-2)(r+2)\sigma$. Since $\mathbb E(x^2-y^2)=m-n$, the Cauchy--Schwarz inequality gives $(m-n)^2\leq\gamma'\,\mathbb E\sigma(r+2)\leq2(m^2+n^2+2)\gamma'^2+8(N+2)\gamma'$, so $\gamma'\geq\gamma$.
\end{proof}

\section{Inverse Theorem}
\begin{theorem}\label{2.1}
For each $B\geq1$, there is $\nu=\nu(B)\in\{2,3,\dots\}$ such that the following holds for $t\geq\nu$. Let $a:\mathbb{Z}\to\mathbb{Z}$ be finitely supported, and let $f\in L^2(\mathbb{T})$. If $\lVert a-\widehat f\rVert_2^2\leq t/\nu$ and $\int_{t/\nu}^{\nu t}H_f(s)\,ds/s\leq B\log\nu$, then there is a progression sum $\mathscr{P}$ with at most $\nu$ terms, each of at most $\lVert a\rVert_2^2$ points, such that $\lVert a-\mathscr{P}\rVert_2^2\leq\nu t$.
\end{theorem}
The strategy for the proof is as follows. For each $\nu$, we take a counterexample $(a,f,t_0)$ and construct from $f$ a function $Y$ on $\mathbb T$ such that $\lVert Y\rVert_1$ is bounded independently of $\nu$ and $\widehat Y$ approximates $a$ on some $I(m)$. We cover most of the set where $\widehat Y$ is large by almost disjoint sets $A_j$, and decompose $Y$ into corresponding functions $Y_j$, of which only $O(1)$ have large $L^1$ norm. Applying a difference operator for each of these, and Lemma~\ref{1.2} to the others, we find $O(1)$ large sets $S_i$ such that $\lVert\prod_i\delta_{s_i}a\rVert_2^2\leq\sqrt\nu\,t_0$ for all $s_i\in S_i$. Lemma~\ref{1.5} then gives $\mathscr P$. The key difference from \cite{A} is that the covering is more efficient, which avoids the many technicalities of that proof.

\begin{proof}
Suppose the theorem fails for some $B$, so that for each $\nu$ there is a counterexample $(a,f,t_0)$, with $t_0$ in place of $t$. Let $l=l(B)$ be a large integer, and let $\nu\to\infty$. The interval $[t_0/\sqrt\nu,\sqrt\nu\,t_0]$ contains $\gg\log\nu/\log l$ intervals $[r,rl^8]$ with disjoint interiors, so one of them, $[r,s]$, satisfies $\int_r^sH_f(x)\,dx/x\ll\log l$. Since $H_f(x)/x$ is decreasing, we also have $H_f(s)\ll\log l$.
Put $t=rl^4=sl^{-4}$. With $u$ as in Lemma~\ref{1.1}, let $Y=uf1_{\{\lvert f\rvert\geq r\}}$, $y=\widehat{Y}$, $L=\lVert Y\rVert_1$ and $E=\{n:\lvert y(n)\rvert\geq l^{-1}\}$.

We have $\lvert uf\rvert\leq2\min(\lvert f\rvert,s)$ and $\lVert u-1\rVert_2^2=\lVert u\rVert_2^2-1\leq\exp(H_f(s)/s)-1\ll s^{-1}\log l$. Integrating the inequality $\int_r^s\log(1+\lvert f\rvert^2/x^2)\,dx\gg\min(\lvert f\rvert^2/r,\lvert f\rvert,s)$ over $\mathbb T$, we obtain $L\ll\log l$, $\lVert Y-uf\rVert_2^2\ll r\log l$ and $\lVert Y\rVert_2^2\leq2sL\ll s\log l$.

Let $\Pi$ be a product of $O(1)$ operators $\delta_h$ for which $w=\Pi a$ satisfies $\lVert w\rVert_2^2>t$, and let $m$ be the least integer with $\lVert w1_{I(m)}\rVert_2^2>t$; recall that $I(m)=\{m,m-1,\dots\}$. We have $\widehat{u-1}(n)=0$ for $n\leq0$ and $\sum_{n<m}\lvert w(n)\rvert\leq\sum_{n<m}\lvert w(n)\rvert^2\leq t$, so $\lVert(\widehat{u-1}*w)1_{I(m)}\rVert_2\leq\lVert u-1\rVert_2\,t$. Combining this with $\lVert y-\widehat u*a\rVert_2\leq\lVert Y-uf\rVert_2+2\lVert\widehat f-a\rVert_2\ll\sqrt{r\log l}$, we get
\begin{equation}\label{eq2.1}
\lVert(\Pi y-w)1_{I(m)}\rVert_2^2\ll\lVert u-1\rVert_2^2\,t^2+r\log l\ll tl^{-3}.
\end{equation}

The set $E$ has at most $\lVert Y\rVert_2^2l^2\ll_l t$ elements. Let $E'\subset E$ with $\lvert E'\rvert>tl^{-4}$, and let $g(\theta)=\sum_{n\in E'}\overline{y(n)}\lvert y(n)\rvert^{-1}e(-n\theta)$. By H\"older's inequality,
$\lvert E'\rvert l^{-1}\leq\int Yg\,d\theta\leq\lVert Y\rVert_{4/3}\lVert g\rVert_4\leq(L\lVert Y\rVert_2)^{1/2}\lVert1_{E'}*1_{E'}\rVert_2^{1/2}$,
so $\lVert1_{E'}*1_{E'}\rVert_2^2\gg_l t^3$. The Balog--Szemer\'edi--Gowers theorem and the Pl\"unnecke--Ruzsa inequality \cite{TV} now give a set $A=-A$ with $0\in A$ and $\lvert4A\rvert\ll_l t$ that contains $\gg_l t$ elements of $E'$. Iterating this, we can cover all but $tl^{-4}$ elements of $E$ by $O_l(1)$ such sets.

Let $k$ be the least integer such that, for some $C=C(l)$ and infinitely many $\nu$, all but $tl^{-4}$ elements of $E$ are covered by $k$ sets $A_j=-A_j$ with $0\in A_j$, $\lvert4A_j\rvert\leq Ct$ and $\lvert A_j\cap E\rvert\geq t/C$. We keep only these $\nu$, and fix such $A_1,\dots,A_k$. By Ruzsa's covering lemma \cite{TV}, $3A_j\subset X_j+2A_j$ for some $X_j$ with $\lvert X_j\rvert\ll_l1$. Repeating this, we find $\lvert nA_j\rvert\leq\lvert(n-2)X_j+2A_j\rvert\leq n^{\lvert X_j\rvert}\lvert2A_j\rvert$ for $n\geq2$, so there is $1\leq m_j\ll_l1$ with $\lvert(m_j+1)A_j\rvert\leq(1+l^{-4})\lvert m_jA_j\rvert$. Put $A_j'=2m_jA_j$. The function $\Phi_j=\lvert\widehat{1_{m_jA_j}}\rvert^2/\lvert m_jA_j\rvert$ is nonnegative, with $\lVert\Phi_j\rVert_1=1$ and $\widehat{\Phi_j}(n)=\lvert m_jA_j\cap(n+m_jA_j)\rvert/\lvert m_jA_j\rvert$. We claim that
\begin{equation}\label{eq2.2}
(1-l^{-4})1_{A_j}\leq\widehat{\Phi_j}\leq1_{A_j'}\quad\text{and}\quad\sup_{x\in\mathbb{Z}}\,\lvert A_i'\cap(x+A_j')\rvert=o(t)\quad(i\neq j).
\end{equation}
The first part holds because $m_jA_j\cup(n+m_jA_j)\subset(m_j+1)A_j$ for $n\in A_j$. If the second part failed, Ruzsa's triangle inequality \cite{TV} would give $\lvert4(A_i+A_j)\rvert\ll_l t$ along a subsequence, and we could replace $A_i$ and $A_j$ by the set $A_i+A_j$, contradicting the minimality of $k$.

For $i\neq j$, we have $\int(\Phi_i*\lvert Y\rvert)(\Phi_j*\lvert Y\rvert)\,d\theta\leq L^2\lvert A_i'\cap A_j'\rvert=o(t)$ by \eqref{eq2.2} and Parseval's identity.
If $k\geq1$, partition $\mathbb T$ into sets $U_1,\dots,U_k$ such that $\Phi_j*\lvert Y\rvert=\max_i\Phi_i*\lvert Y\rvert$ on $U_j$, and let $Y_j=Y1_{U_j}$. On $\mathbb T\setminus U_j$, the maximum is attained by some $\Phi_i*\lvert Y\rvert$ with $i\neq j$, so $\int_{\mathbb T\setminus U_j}(\Phi_j*\lvert Y\rvert)^2\,d\theta=o(t)$. Since $0\leq\widehat{\Phi_j}\leq1$, this gives
\begin{equation}\label{eq2.4}
\lVert\widehat{\Phi_j}(y-\widehat{Y_j})\rVert_2^2\leq\int_{\mathbb T\setminus U_j}(\Phi_j*\lvert Y\rvert)\lvert Y\rvert\,d\theta\leq o(\sqrt t)\lVert Y\rVert_2=o(t).
\end{equation}
Each $A_j\cap E$ has at least $t/C$ elements, so by \eqref{eq2.2} and \eqref{eq2.4} it contains some $n$ with $\lvert\widehat{Y_j}(n)\rvert\geq1/2l$. Hence $k/2l\leq\sum_j\lVert Y_j\rVert_1\leq L\ll\log l$, and $k\ll l\log l$. Let $J$ be the set of $j$ with $4\pi\lVert Y_j\rVert_1\geq\log l$, so that $\lvert J\rvert\ll1$. Observe that this bound may depend on $B$ but not on $l$.

For each $i\in J$, we now construct $S_i=-S_i\subset2A_i$ with $0\in S_i$ and $\lvert S_i\rvert\gg_l t$ such that $\lVert(\delta_hy)1_{A_i'}\rVert_2^2\ll tl^{-4}$ for all $h\in2S_i$.
Choose $\theta_1,\dots,\theta_M\in\mathbb{T}$ independently with density $\lvert Y\rvert/L$, and let $\tilde y(n)=LM^{-1}\sum_{j\leq M}Y(\theta_j)\lvert Y(\theta_j)\rvert^{-1}e(-n\theta_j)$.
Since $\mathbb E\tilde y(n)=y(n)$ and $\mathbb E\lvert\tilde y(n)-\nobreak y(n)\rvert^2\leq L^2/M$, we can fix $M\ll_l1$ and $\theta_1,\dots,\theta_M$ such that $\lVert(\tilde y-y)1_{3A_i'}\rVert_2\leq \sqrt t\,l^{-2}$. Divide $\mathbb{T}^M$ into $O_l(1)$ cubes of side length at most $\sqrt t\,L^{-1}\lvert A_i'\rvert^{-1/2}l^{-2}$. By the pigeonhole principle, there is $G_i\subset A_i$ with $\lvert G_i\rvert\gg_lt$ such that the points $(n\theta_1,\dots,n\theta_M)$ with $n\in G_i$ all lie in the same cube. Let $S_i=G_i-G_i$. For $h\in2S_i$, we have $\lVert(\delta_h\tilde y)1_{A_i'}\rVert_2^2\ll tl^{-4}$, and the same bound holds for $y$ because $A_i'-h\subset3A_i'$.

Fix $s_i\in S_i$ for each $i\in J$, and choose $h_i\in S_i$ independently and uniformly at random. Given $d_i\in\{h_i,h_i+s_i\}$, let $\Pi=\prod_{i\in J}\delta_{d_i}$ and $x_T=\sum_{i\in T}d_i$ for $T\subset J$. With probability $1-o(1)$, the following holds for all choices of the $d_i$ and every $T\subset J$:
\begin{equation}\label{eq2.6}
\begin{aligned}
\lVert(\Pi y)1_{x_T+A_j'}\rVert_2^2&\ll tl^{-4}\qquad(j\in J),\\
\lVert(\Pi y-(-1)^{\lvert T\rvert}\tau_{x_T}y)1_{x_T+A_j'}\rVert_2^2&\ll tl^{-4}\qquad(j\notin J).
\end{aligned}
\end{equation}
To prove this, we expand $\Pi y=\sum_{T'\subset J}(-1)^{\lvert T'\rvert}\tau_{x_{T'}}y$. Suppose that $T\mathbin\triangle T'$ contains some $i\neq j$. Since $S_i\subset A_i'$, \eqref{eq2.2} gives $\Pr(n+x_{T'}\in x_T+A_j')\leq o(t)/\lvert S_i\rvert=o(1)$ for each $n$ and any values of the other $h_{i'}$, and so $\mathbb{E}\lVert(\tau_{x_{T'}}y)1_{x_T+A_j'}\rVert_2^2=o(\lVert y\rVert_2^2)=o(t)$. The remaining terms sum to $(-1)^{\lvert T\rvert}\tau_{x_T}\delta_{\pm d_j}y$ if $j\in J$, where $d_j\in2S_j$, and to $(-1)^{\lvert T\rvert}\tau_{x_T}y$ otherwise.

Suppose that \eqref{eq2.6} holds but $w=\Pi a$ has $\lVert w\rVert_2^2>t$ for some choice of the $d_i$. Put $I=I(m)$, with $m$ as in \eqref{eq2.1}. We claim that $\lVert w1_{I\cap(x_T+A_j)}\rVert_2^2\ll tl^{-2}$ for all $j$ and $T$. For $j\in J$, this is immediate from \eqref{eq2.1} and \eqref{eq2.6}. For $j\notin J$, let $w'=(-1)^{\lvert T\rvert}\tau_{-x_T}w$, $I'=I-x_T$ and $b=w'1_{A_j}$, so that $\lVert(w'-y)1_{I'\cap A_j'}\rVert_2^2\ll tl^{-3}$ by \eqref{eq2.1} and \eqref{eq2.6}. By \eqref{eq2.2} and the choice of the $A_i$, all but $O(tl^{-4})$ points of $A_j'\setminus A_j$ satisfy $\lvert y\rvert<l^{-1}$ and hence $\lvert y\rvert\leq\lvert w'-y\rvert$, since $w'$ is integer-valued. At the remaining $O(tl^{-4})$ points, we use $\lvert y\rvert\leq L$. Together with \eqref{eq2.2}, this gives the two estimates
$$\lVert y1_{I'\cap(A_j'\setminus A_j)}\rVert_2^2\ll tl^{-3}\quad\text{and}\quad\lVert(1-\widehat{\Phi_j})y1_{A_j}\rVert_2^2\leq\lVert y\rVert_2^2l^{-8}\ll tl^{-3}.$$
Consequently, $\lVert(b-\widehat{\Phi_j}y)1_{I'}\rVert_2^2\ll tl^{-3}$, and by \eqref{eq2.4}, $\lVert(b-\widehat{\Phi_j}\widehat{Y_j})1_{I'}\rVert_2^2\ll tl^{-3}$. We now apply Lemma~\ref{1.2} to $\Phi_j*Y_j$. Since $4\pi\lVert\Phi_j*Y_j\rVert_1\leq4\pi\lVert Y_j\rVert_1<\log l$, we obtain $\lVert b1_{I'}\rVert_2^2\ll(1+tl^{-3})l\ll tl^{-2}$, which proves the claim.

There are $O(l\log l)$ sets $x_T+A_j$. Outside them, $\lvert\Pi y\rvert\ll l^{-1}$ except at $O(tl^{-4})$ points, where $\lvert\Pi y\rvert\ll\log l$. Since $\lvert w\rvert\leq2\lvert w-\Pi y\rvert$ whenever $\lvert\Pi y\rvert\leq1/2$, \eqref{eq2.1} and the claim give $t<\lVert w1_I\rVert_2^2\ll tl^{-3}+(l\log l)tl^{-2}$, a contradiction for large $l$.

We can therefore choose $h_i\in S_i$ such that $\lVert\Pi a\rVert_2^2\leq t$ for all choices of the $d_i$. From $\delta_{h_i+s_i}-\delta_{h_i}=\tau_{h_i}\delta_{s_i}$ and the triangle inequality, we obtain
$$\Bigl\lVert\prod_{i\in J}\delta_{s_i}a\Bigr\rVert_2=\Bigl\lVert\prod_{i\in J}(\delta_{h_i+s_i}-\delta_{h_i})a\Bigr\rVert_2\leq2^{\lvert J\rvert}\sqrt t.$$
The $s_i\in S_i$ were arbitrary, so \eqref{eq2.2} and Lemma~\ref{1.5} give $\mathscr{P}$ with $O_l(1)$ terms, each of $O_l(\lVert a\rVert_1)$ points, such that $\lVert a-\mathscr{P}\rVert_2^2\ll_l t$. Since $\lVert a\rVert_1\leq\lVert a\rVert_2^2$, we may split each term into $O_l(1)$ progressions of at most $\lVert a\rVert_2^2$ points. But $t\leq\sqrt\nu\,t_0$, which contradicts the choice of $a$ for large $\nu$.
\end{proof}
The inverse Littlewood theorem now quickly follows, and generalises to integer-valued functions.
\begin{corollary}\label{2.2}
Let $K>0$ and $0<\eta\leq1$. There is $m=m(K,\eta)$ such that the following holds. If $a:\mathbb{Z}\to\mathbb{Z}$ is finitely supported and nonzero with $\lVert\widehat{a}\rVert_1\leq K\log\lVert a\rVert_2^2$, then there is a progression sum $\mathscr{P}$ with at most $m$ terms, each of at most $\lVert a\rVert_2^2$ points, such that $\lvert\{n:\mathscr{P}(n)\neq a(n)\}\rvert\leq\lVert a-\mathscr{P}\rVert_2^2\leq\lVert a\rVert_2^{2\eta}$.
\end{corollary}

\begin{proof}
Put $B=1+4\pi K/\eta$, $\nu=\nu(B)$ and $m=\lceil\nu^{2/\eta}\rceil$. If $\lVert a\rVert_2^2<\nu^{2/\eta}$, write $a$ as a sum of $\lVert a\rVert_1\leq\lVert a\rVert_2^2$ functions $\pm1_{\{n\}}$. Otherwise, $[1,\lVert a\rVert_2^{2\eta}]$ contains at least $\eta\log\lVert a\rVert_2^2/4\log\nu$ intervals $[t/\nu,\nu t]$ with disjoint interiors. By \eqref{eq1.1}, the integrals of $H_{\widehat{a}}(s)/s$ over them sum to at most $\pi K\log\lVert a\rVert_2^2$, so one of them is at most $B\log\nu$. Apply Theorem~\ref{2.1} with $f=\overline{\widehat a}$ and this $t$.
\end{proof}

\section{Strong Theorem}
We use an inelegant but efficient computer-assisted argument. The idea is to split $\int_0^\infty H_f(s)\,ds/s=\pi\lVert f\rVert_1$ at $s=1$, where $f=\widehat{1_A}$. A finite search shows that the integral over $[0,1]$ is larger for every non-progression than for any progression, which gives the gap in Theorem~\ref{3.2}. A straightforward induction, in which $A$ is split into its even and odd elements, shows that the integral over $[1,\infty)$ is at least $\pi\lVert\widehat{1_{[N]}}\rVert_1-\beta$, where $\beta$ is the constant defined below. The computer searches and calculations are formulated in Lean \cite{L}.

Let $z$ be uniformly distributed on $\partial\mathbb D$. For a nonempty $A\subset\mathbb Z$ of size $N$, write $f(z)=\sum_{n\in A}z^n$, $D_N(z)=1+z+\dots+z^{N-1}$ and $\lambda_N=\pi\mathbb E\lvert D_N\rvert$. Recall that $M_f(s)=\exp\mathbb E\log(s^2+\lvert f\rvert^2)$ and $T(f)=\int_1^\infty H_f(s)\,ds/s$. Put $\beta=2+\log4+\int_0^1\mathbb E\log(s^2\sin^2\theta+\sin^2\varphi)\,ds=2.6075\dots$,
where $\theta$ and $\varphi$ are independent and uniformly distributed on $[0,\pi/2]$. Put $\beta_N=\beta$ for $N\geq4$, $\mu_N=(4/\pi)\log2$ for $N\geq7$, and define the remaining values by
$$\begin{pmatrix}\beta_1\\\beta_2\\\beta_3\end{pmatrix}=\begin{pmatrix}2.264\\2.491\\2.552\end{pmatrix},\qquad
\begin{pmatrix}\mu_3\\\mu_4\\\mu_5\\\mu_6\end{pmatrix}=\begin{pmatrix}0.77\\0.77\\0.86\\0.86\end{pmatrix}.$$
We use Proposition~\ref{3.1} to bound $\int_0^1H_f(s)\,ds/s$ from above by $\beta_N$ for progressions, and $\int_1^2H_f(s)\,ds/s$ from below by $\mu_N$ for non-progressions.

\begin{proposition}\label{3.1}
Let $A\subset\mathbb Z$ have size $N$.\\
(a) For $1\leq n\leq N$, we have $\lambda_N-\lambda_n\leq(4/\pi)\log(N/n)$.\\
(b) If $A$ is a progression, then $\int_0^1H_f(s)\,ds/s\leq\beta_N$.\\
(c) Otherwise, $N\geq3$, $\int_0^1H_f(s)\,ds/s\geq\beta+\pi/250$ and $\int_1^2H_f(s)\,ds/s\geq\mu_N$.
\end{proposition}

\begin{proof}
(a) From the identities $\sin^2n\theta=\sin\theta\sum_{k=1}^n\sin(2k-1)\theta$ and $\lvert\sin\theta\rvert=(8/\pi)\sum_{j\geq1}\sin^2j\theta/(4j^2-1)$, we obtain
$$\lambda_N=\int_0^\pi\frac{\lvert\sin N\theta\rvert}{\sin\theta}\,d\theta=\frac{16}\pi\sum_{j\geq1}\frac1{4j^2-1}\sum_{k=1}^{jN}\frac1{2k-1}.$$
By the convexity of $1/x$, we have $2/(2k-1)\leq\int_{k-1}^kdx/x$ for $k\geq2$, so $\sum_{k=jn+1}^{jN}1/(2k-1)\leq\log(N/n)/2$ for every $j\geq1$. This gives the claim because $\sum_{j\geq1}1/(4j^2-1)=1/2$.

(b) We may take $f=D_N$, because $\lvert f\rvert$ and $\lvert D_N\rvert$ have the same distribution. For $N\leq3$, we check the bound by computer. Let $N\geq4$. From $\mathbb E\log\sin^2\theta=-\log4$, we obtain $\int_0^1H_{D_N}(s)\,ds/s=2+\log4+\int_0^1\mathbb E\log(s^2\sin^2\theta+\sin^2N\theta)\,ds$.
Put $x=(s^2\cos^2\theta+\cos^2\varphi)/(1+s^2)$, so that $-\log(s^2\sin^2\theta+\sin^2\varphi)=-\log(1+s^2)+\sum_{m\geq1}x^m/m$. Each $x^m$ is a linear combination of the functions $\cos2j\theta\cos2k\varphi$, $j,k\geq0$, with nonnegative coefficients. Since $\mathbb E\cos2j\theta\cos2kN\theta\geq\mathbb E\cos2j\theta\cos2k\varphi$, we conclude that $\int_0^1H_{D_N}(s)\,ds/s\leq\beta$.

(c) Since $\log M_f(s)$ is an increasing convex function of $\log s$, Jensen's inequality on the intervals $[0,0.1]$, $[0.1,0.3]$, $[0.3,0.6]$, $[0.6,1]$, $[1,1.5]$ and $[1.5,2]$ gives
\begin{align*}
\int_0^1H_f(s)\,\frac{ds}s&\geq2+\tfrac1{10}\log\bigl(M_f(0.0367)M_f(0.1911)^2M_f(0.4414)^3M_f(0.7915)^4\bigr),\\
\int_1^2H_f(s)\,\frac{ds}s&\geq2-4\log2+\tfrac12\log\bigl(M_f(1.2415)M_f(1.744)\bigr).
\end{align*}

We may assume that $\min A=0$, and we bound the right-hand sides from below using \eqref{eq1.3}. With $m$ and $g$ as in Lemma~\ref{1.6}, let $f_n$ and $g_n$ be the coefficients of $z^n$ in $f$ and $g$, and list the integers $n$ with $(f_n,g_n)\neq(0,0)$ as $0=n_0<n_1<\dots<n_k=m$.

First let $p=1$. For fixed $s$, $V$ and $Q_j$, the right-hand side of \eqref{eq1.3} depends only on the $n_i$ and the pairs $(f_{n_i},g_{n_i})$. If $k>6$, we take $J\leq n_6$, so that it depends only on those with $i\leq6$. We use this for all such $A$ except those with $n_j=jd$ and $f_{n_j}=g_{n_j}=1$ for some $d$ and all $j\leq6$. For these, we take $p=1-z^d$ instead, and let $h$ be the least integer with $d<h<m$ and $(f_h,g_h)\neq(f_{h-d},g_{h-d})$. If there were no such $h$, the elements of $A$ less than $m$ would be the multiples of $d$ in $[0,m)$, and $m-d$ would be one of them because $g_d=1$, making $A$ a progression. For $J\leq h$, the right-hand side of \eqref{eq1.3} depends on $A$ only through $d$, $h$ and $(f_h-f_{h-d},g_h-g_{h-d})$.

These pairs take only finitely many values. We choose the exponents of $z$ in $V$ and the indices $j$ with $Q_j\neq0$ to be linear forms with integer coefficients in the $n_i$, or in $d$ and $h$. If $s$, the pairs, the coefficients of $V$ and the maps $Q_j$ are fixed, then $\mathbb E\lvert V\rvert^2$ and the right-hand side of \eqref{eq1.3} depend only on the signs of finitely many such forms. This leaves finitely many cases, which a computer search \cite{L} reduces to $22$ for the first bound in (c) and $520$ for the second. If $k>6$, the case does not determine $N$, so we replace $\mu_N$ by its maximum $(4/\pi)\log2$ in the second bound. In each case, the search finds $V$ and $Q_j$ for each value of $s$ in the corresponding inequality above. With these choices, \eqref{eq1.3} applied to $A$ or $m-A$ bounds $M_f(s)$ from below, and the two inequalities then give both bounds, which proves (c).
\end{proof}

\begin{theorem}\label{3.2}
For every non-progression $A\subset\mathbb{Z}$ of size $N$, we have $$\lVert\widehat{1_A}\rVert_1\geq\lVert\widehat{1_{[N]}}\rVert_1+1/250.$$
\end{theorem}
\begin{proof}
We show by induction on $N$ that $T(f)\geq\lambda_N-\beta_N$ for all $A$ of size $N$. Since $\pi\mathbb E\lvert f\rvert=\int_0^1H_f(s)\,ds/s+T(f)$ by \eqref{eq1.1}, the theorem follows from this bound and Proposition~\ref{3.1}(c). For a progression $A$, we have $\pi\mathbb E\lvert f\rvert=\lambda_N$, and the bound follows from Proposition~\ref{3.1}(b).

Suppose that the bound fails for a non-progression $A$. Translating and dilating $A$ does not change the distribution of $\lvert f\rvert$, so we may write $f$ as in Lemma~\ref{1.7} with $m\geq n$. By \eqref{eq1.4}, the induction hypothesis and Proposition~\ref{3.1}(a), we have $\log(1+1/M_f(1))\leq T(f)-T(p)<\lambda_N-\beta_N-\lambda_m+\beta_m\leq(4/\pi)\log(N/m)$.
From this and Bernoulli's inequality, we obtain $1/(1+M_f(1))<1-(m/N)^{4/\pi}\leq4n/\pi N$, and the superadditivity of $\exp\mathbb E\log$ gives $M_f(4/e)\geq M_f(1)+16/e^2-1>\pi N/4n$. Since $H_f(s)/s$ is a decreasing convex function of $\log s$, Jensen's inequality gives $$\int_1^2H_f(s)\,\frac{ds}s\geq\log(e^2M_f(4/e)/16)>\log(\pi e^2N/64n).$$
Using this and Proposition~\ref{3.1}(c) in \eqref{eq1.5}, together with the induction hypothesis, we find that $T(f)\geq\lambda_N-\beta_N+\Delta$, where
$$\Delta=\gamma+\max\Bigl(\mu_N,\log\frac{\pi e^2N}{64n}\Bigr)+\frac{\lambda_m+\lambda_n}2-\lambda_N+\beta_N-\frac{\beta_m+\beta_n}2.$$
Recall that $2(m^2+n^2+2)\gamma^2+8(N+2)\gamma=(m-n)^2$ and $\gamma\geq0$.

It remains to show that $\Delta\geq0$. For $N<20$, this is checked by computer. Let $N\geq20$, and put $x=(m-n)^2/N^2$ and $y=-(2/\pi)\log(1-x)$. Proposition~\ref{3.1}(a) gives $\lambda_m+\lambda_n\geq2\lambda_N+(4/\pi)\log(mn/N^2)$, where $4mn/N^2=1-x$, so $\Delta\geq\gamma-y+\max(0,\log(\pi e^2N/64n)-(4/\pi)\log2)$. Dividing the equation for $\gamma$ by $N^2$, we get $(8/N+16/N^2)\gamma+(1+x+4/N^2)\gamma^2=x$. For $x\leq1/2$, we have $(8/N+16/N^2)y+(1+x+4/N^2)y^2\leq x$, because the left-hand side is a convex function of $x$ that vanishes at $x=0$ and is less than $1/2$ at $x=1/2$. Hence $\gamma\geq y$ and $\Delta\geq0$ in this range.

For $x\geq1/2$, it suffices that $\gamma-y+\log(\pi e^2N/64n)-(4/\pi)\log2$ is positive. This is true at $x=1/2$, where $\gamma\geq y$ and $n/N=(2-\sqrt2)/4$, and hence for all $x\geq1/2$, because $\gamma$ and $\log(N/n)-y=(1-2/\pi)\log(N/n)+(2/\pi)\log(4m/N)$ increase with $x$. This proves the theorem.
\end{proof}

Cursory numerical searches give the impression that the optimal value of the gap is attained by $A=\{0,1,4,5\}$, though a proof eludes us.
\begin{conjecture}\label{3.3}
The optimal constant in Theorem~\ref{3.2} is exactly
$$\frac{16}{15\pi}\Bigl(2-5\sqrt2+2\sqrt{4+2\sqrt2}\Bigr)=0.0526\dots.$$
\end{conjecture}

\section*{Acknowledgements and Tool Use}
\addcontentsline{toc}{section}{Acknowledgements and Tool Use}

The author used GPT 6.3 Astra and Claude Opus 5.6 to find the proofs and to edit the paper. The author takes responsibility for all claims and any errors therein.

\end{document}